\documentclass[11pt]{elsarticle}
\usepackage[utf8]{inputenc}
\usepackage{amsmath}
\usepackage{amsthm}
\usepackage{amssymb}
\usepackage{enumerate}
\usepackage{float}
\usepackage{subcaption}
\usepackage{tikz}
\usetikzlibrary{patterns}
\usepackage{hyperref}
\usepackage[normalem]{ulem}
\usepackage[margin=3cm]{geometry}

\newcommand\junk[1]{}

\newtheorem{theorem}{Theorem}[section]
\newtheorem{prop}[theorem]{Proposition}
\newtheorem{corollary}[theorem]{Corollary}
\newtheorem{definition}[theorem]{Definition}
\newtheorem{remark}[theorem]{Remark}
\newtheorem{example}[theorem]{Example}
\newtheorem{lemma}[theorem]{Lemma}
\newtheorem{observation}[theorem]{Observation}
\newtheorem{problem}[theorem]{Open problems}
\newtheorem{exam}[theorem]{Example}

\def\qed{\hfill$\Box$}
\def\zo{\{0, 1\}^n}

\newcommand\DOI[1]{{\tt  DOI:#1}}

\def\mi{\mathbf{minT} }
\def\ma{\mathbf{maxF} }
\def\abv{\mathbf{above}}
\def\blw{\mathbf{below}}
\def\minl{\mathbf{min}}
\def\maxl{\mathbf{max}}
\def\bx{\mathbf{x}}
\def\cA{\mathcal{A}}
\def\cT{\mathcal{T}}

\def\cF{\mathcal{F}}
\def\cG{\mathcal{G}}
\def\cS{\mathcal{S}}
\def\cX{\mathcal{X}}
\def\cY{\mathcal{Y}}
\def\cZ{\mathcal{Z}}
\def\cC{\mathcal{C}}
\def\cD{\mathcal{D}}
\def\cB{\mathcal{B}}
\def\Hs{\mathcal{H}}

\def\bz{\mathbf{z}}

\begin{document}
\begin{frontmatter}
\title{Monotone Boolean Functions with Antichain Boundary}

\author[boros]{Endre Boros\fnref{bor}}
\author[renyi]{P\'eter L. Erd\H os\fnref{elp}}
\author[turan]{Gy\"orgy Tur\'an\fnref{tur}}
\address[boros]{MSIS Department and RUTCOR, Rutgers Business School, Rutgers University, New Jersey, USA \\ {\tt email}: endre.boros@rutgers.edu}
\address[renyi]{Alfr\'ed R{\'e}nyi Institute of Mathematics, Re\'altanoda u 13-15 Budapest, 1053 Hungary\\  {\tt email}: erdos.peter@renyi.hu}
\address[turan]{University of Illinois at Chicago, HUN-REN-SZTE Research Group on AI\\ {\tt email}: gyt@uic.edu}
\fntext[bor]{The author is humbly thankful for the continued and significant support he received from God.}
\fntext[elp]{Partially supported  by the National Research, Development and Innovation Office -- NKFIH grant SNN~135643, K~132696.}
\fntext[tur]{Partially supported by grants NSF 2217023, NSF 2240532 and Project 2024-1.2.3-HU-RIZONT-2024-00017,
financed by the Ministry of Culture and Innovation of Hungary from the National Research, Development and Innovation Fund, under the 2024-1.2.3-HU-RIZONT funding scheme. }

\begin{abstract}
We consider a new class of monotone Boolean functions, those having an antichain boundary, referred to as ABM functions. Such functions correspond to splits of maximal antichains in the sense of P.L. Erd\H{o}s and N. Graham. We study this connection, including methods to obtain splits, and a characterization of the family of splits.
Every monotone Boolean function can be turned into an ABM function by flipping points in its boundary. This fact raises several questions including the distance of monotone functions from ABM functions, which is also useful for the asymptotic enumeration of ABM functions. We briefly consider computational aspects of ABM functions as well.
\end{abstract}
\end{frontmatter}

\section{Introduction}\label{sec:ABM}
Monotone Boolean functions or equivalent concepts have been studied
in combinatorics, algebra, complexity theory and other areas,
since Dedekind introduced the problem of counting $n$-variable monotone Boolean functions in 1897.

The research of Gyula O. H. Katona, focused around extremal set theory, is related to monotone Boolean functions in different ways, mainly in the context of search theory and database theory.
In \cite{katona1}, monotone Boolean functions are used to encode constructions in various combinatorial optimization problems, providing a natural way to describe compatible subsets of sets of finite constraints. The problem is to minimize  checks/tests in a global optimization procedure. The paper studies the so-called KK-MBF class, where KK refers to the seminal Kruskal-Katona theorem.  Optimal constructions are described for shadow minimization.
Paper \cite{katona2} investigates the feasibility of using reinforcement learning to solve combinatorial optimization problems, in particular, the problem of query-based monotone Boolean function reconstruction. Here the focal objects are again shadow minimizing KK-BMFs. In \cite{katona3} the authors study the number of queries needed to identify a monotone Boolean function where after deleting the redundant conjunctions, there  are $k$ remaining ones. In other words, the task is to determine upfamilies with $k$ minimal elements.

\bigskip\noindent
 In this paper we discuss some questions about the \textit{boundary of monotone functions}.
The boundary of a monotone Boolean function consists of the minimal true and maximal false points. It is a useful concept for determining combinatorial and algorithmic properties of a function. We consider properties of monotone Boolean functions for which boundary points are pairwise incomparable.

\medskip

The set $\mi(f)$ of \emph{minimal true points} of a monotone Boolean function $f$, corresponding to the set of terms in the unique monotone disjunctive normal form (DNF) of $f$ provides a basic representation of $f$. Dually, the set $\ma (f)$ of \emph{maximal false points} corresponds to the unique monotone conjunctive normal form (CNF) of $f$. The \emph{boundary} of $f$ is $B(f) = \mi (f) \cup \ma (f)$.

The majority function $MAJ_n$ is a basic example of a monotone function. Here the set $\mi (MAJ_n)$ is the set of points with $\lceil n/2 \rceil$ ones and $\ma (MAJ_n)$ is the set of points with $\lceil n/2 \rceil - 1$ ones. The bipartite graph of comparable pairs induced by the boundary of the majority function has been much studied (see, for example, \cite{Knuth}, and more recently \cite{Mutze}). At the other extreme, for the $n$-variable monotone Boolean function $x_1$ it holds that $\mi (x_1) = \{10\ldots 0\}$ and $\ma (x_1) = \{01\ldots 1\}$. Thus the boundary of this function is an antichain.

\bigskip

Having an antichain boundary seems to be a natural property of monotone Boolean functions which, to our knowledge, has not been studied so far. We refer to monotone Boolean functions with this property as \emph{ABM (antichain boundary monotone)} Boolean functions.

There are several ways to construct ABM functions. Note that the boundary of an ABM functions is a \textit{maximal} antichain, as every point outside the boundary is comparable to some boundary point.
The constructions of ABM functions are closely related to the \textit{splitting property} of maximal antichains of the hypercube poset. A \emph{split} of a maximal antichain is a partition such that the hypercube is the union of the up-closure of one block and the down-closure of the other. It is known that \textit{every maximal antichain in the hypercube has a split}. This was discovered by  P.L. Erd\H{o}s and N. Graham  \cite{Graham} and was  coined the  \emph{splitting property of the hypercube}

The result and the notion were published only later, by Ahlswede, Erd\H{o}s and Graham in  \cite{AEG}, along with a more general theorem. The splitting property has also been studied for other classes of posets  and in the context of homomorphism duality in constraint satisfaction problems (see \cite{DS}-\cite{Hell}).

The splitting property implies that every maximal antichain is the boundary of some ABM function. Extending an argument of \cite{Graham}, we give a characterization of \textit{all} splits of a maximal antichain in terms of linear orders of level sets.

We consider the relationship between ABM functions and general monotone Boolean functions from several aspects.
It follows directly from the splitting property that for every monotone Boolean function $f$ there is an ABM function $g$ such that $B(g) \subseteq B(f)$.  We also give a constructive argument for this fact in terms of a transformation switching the function values at certain boundary points.
The minimal number of switches necessary defines a \textit{distance}
between general monotone Boolean functions and ABM functions. It turns out, perhaps surprisingly, that the closest ABM function may involve
switches \textit{outside the boundary}. On the other hand, switches can be restricted to an appropriately defined \textit{extended boundary}.

The fact that every maximal antichain is the boundary of some ABM function suggests that there are many ABM functions.  Let $M(n)$ be  the number of $n$-variable monotone Boolean function and $ABM(n)$ be the number of $n$-variable ABM functions.
A simple construction showing $ABM(n) \ge M(n-1)$ is the following. Let $f(x_1, \ldots, x_{n-1})$ be a monotone Boolean function, and define
$g(x_1, \ldots, x_{n-1}, x_n) = f(x_1, \ldots, x_{n-1})$.
We show that $\log ABM(n) \sim \log M(n)$, where $ABM(n)$ is the number of $n$-variable ABM functions and  $M(n)$ is the number of $n$-variable Boolean functions. In view of results of Ilinca and Kahn~\cite{Il}, this is about twice the logarithm of the number of maximal antichains. The proof combines distance considerations with the structural description of almost all monotone Boolean functions given by Korshunov~\cite{K}.

\bigskip

The paper is structured as follows. After preliminaries in Section~\ref{sec:pre}, in Section~\ref{sec:connections} we discuss splits and their connections to ABM functions. Basic results about the boundary graph are given in Section~\ref{sec:boundarygraph}.
Section~\ref{counting} presents the asymptotic counting result. The results on closest ABM functions are given in Section~\ref{sec:approx}. In Section~\ref{closest} we give some remarks on the computational aspects of ABM functions.

\section{Preliminaries}\label{sec:pre}

Vectors (or truth assignments)  $X, Y \in \{0, 1\}^n$, where $X = (x_1, \ldots, x_n)$ and $Y = (y_1, \ldots, y_n)$, are comparable, denoted by $X \le Y$ if $x_i \le y_i$ for $i= 1, \ldots, n$;  $X < Y$ if $X \le Y$ and $X \neq Y$. The vector obtained from $X$ by flipping its $i$'th component is denoted by $X^{(i)}$. More generally, $X^{(I)}$ is obtained by flipping components in $I$. Also, $Y$ covers $X$, written as $X \prec Y$ or $Y\succ X$, if $X < Y$ and there is no $Z$ such that $X < Z < Y$. If $X \prec Y$ then there is a unique $i$ such that $Y = X^{(i)}$, and in this case it also holds that $x_i = 0$. The \textbf{weight} $|X|$ of $X$ is the number of ones in $X$ (called also as the \textbf{Hamming weight} of $X$). Viewing binary vectors as characteristic vectors of subsets of $[n]=\{1,2,...,n\}$, we will also use set notation when it is more convenient. Then $X \le Y$ becomes $X \subseteq Y$, etc. Subsets of $\zo$, corresponding to families of subsets of $[n]$, are written calligraphic type.

For $\cS \subset \zo$, its \textbf{up-closure} is
\begin{displaymath}
\cS^+=\{X \in \zo :\exists Y \in \cS,\,\, Y \le X\},
\end{displaymath}
its \textbf{down-closure} is
\begin{displaymath}
\cS^-=\{X\in \zo:\exists Y\in \cS, \,\, Y \ge X\}
\end{displaymath}
and
\begin{equation}\label{eq:wedge}
\abv(\cS) = \cS^+ \setminus \cS ~~~\mbox{and}~~~ \blw(\cS) = \cS^- \setminus \cS.
\end{equation}
The set of minimal (resp., maximal) elements of $\cS$ are denoted by $\minl\c(S)$ (resp., $\maxl\c(S)$).

A set $\cS \subseteq \zo$  is an \textbf{antichain} if
no two of its elements are comparable. Let $\cS$ be a maximal (not extendable) antichain in $\zo$. Then it follows directly from the definitions that $\zo = \cS^+ \cup \cS^-$.

\medskip\noindent
For a  Boolean function $f : \zo\to \{0, 1\}$, its set of \emph{true points} is $T (f) = \{X \mid f(X) = 1\}$ and its set of \emph{false points} is $F(f) = \{X \mid f(X) = 0\}$.
The \textbf{distance} of two functions $f, g$ is $\|f, g\| = |\{X \, : \, f(X) \neq g(X)\}|$.

A function $f$ is monotone if $X \le Y$ implies $f(X) \le f(Y)$.
In order to exclude trivial cases, we will always assume that functions are not constant. The set of \emph{minimal true points} of $f$ and its set of \emph{maximal false points} of $f$ are
$$
\mi(f)=\minl(T(f))  \quad\text{and}\quad \ma(f)=\maxl(F(f))
$$
for a monotone Boolean function $f$. Furthermore,  $T(f)=\mi(f)^+$ and $F(f)=\ma(f)^-$.

\begin{definition}
The \textbf{boundary} of $f$ is $B(f) = \mi (f) \cup \ma (f)$.
The \textbf{boundary graph} $G_f$ of $f$ is the bipartite graph with vertex set $B(f)$
and edges $(X, Y)$ such that $X \in \ma (f)$, $Y \in \mi (f)$
and $X < Y$. The \textbf{independent sub-boundary} $B^I(f)$ is the set of isolated vertices in $G_f$.
\end{definition}

\bigskip\noindent Now we introduce the main concept studied in this paper.

\begin{definition}
A monotone Boolean function is an \textbf{antichain boundary monotone} (ABM) function if $B(f)$ is an antichain.
\end{definition}

\begin{exam} Consider $f : \zo \to \{0, 1\}$ such that \[ \mi (f) = \{X \, : \, |X|=k, x_1 = 0\}.\]
Then $\ma (f) = \{X \, : \, |X|=k, x_1 = 1\}$ and $B(f)$ is the antichain
$\{X \, : \, |X|=k \}$.
\end{exam}

\medskip\noindent
We close this section with a few simple properties of the notions defined. For every monotone function $f$, the sets $\mi (f)$ and $\ma (f)$ are antichains, with $T(f)= \mi (f) \cup \abv{(\mi(f))}$ and $F(f) = \ma (f) \cup \blw{(\ma(f))}$. For every antichain $\cA$, the Boolean function $f$ such that $T(f) = \cA \cup \abv{(\cA)} $ is monotone with $\mi (f) = \cA$, and the Boolean function $g$ such that $F(g) = \cA \cup \blw{(\cA)}$ is monotone with $\ma (g) = \cA$.

It also follows directly from the definitions that for a monotone function $f$ the partition $(\mi (f), \ma (f))$ of its boundary $B(f)$ implies a partition of $\zo$:
\begin{equation} \label{eq:sp8}
\zo = B(f) \cup \abv{(\mi (f))} \cup \blw{( \ma (f))}.
\end{equation}
If $X \in \ma (f)$ and $Y \in \mi (f)$ then either $X$ and $Y$ are incomparable or $X<Y$. In the latter case $Y$ covers $X$.

\section{ABM functions from maximal antichains}\label{sec:connections}
In this section we will describe
approaches to construct ABM functions. As
the boundary of an ABM function is a maximal antichain, we consider the question of describing the family of ABM functions whose boundary is a given maximal antichain. First we observe that for every maximal antichain, this family is a nonempty, and then we provide a
characterization of all such ABM functions.

We start
with the so-called \emph{splitting property} from \cite{Graham} and \cite{AEG}.
The proof given here is due to P.L. Erd\H{o}s and L. Soukup \cite{how-to-split} and we include it here for completeness.  For a maximal antichain $\cA\subseteq \zo$ a partition $(\cX,\cA\setminus\cX)$, $\cX\subseteq \cA$ is called a \textbf{split} of $\cA$ if $\zo=\cX^+\cup (\cA\setminus\cX)^-$.

\begin{theorem}[Splitting property]\label{tm:AEG1}
Every maximal antichain $\cA$ in $\zo$ has a split.
\end{theorem}
\begin{proof}
\medskip\noindent
Let $\cA \subseteq \zo$ be a maximal antichain and put
\begin{displaymath}
\cF(\cA) = \left \{\langle \cB,\cC\rangle :\cB \subseteq \cA,\,\, \cC\subseteq \cA, \,\, \zo=\cB^+ \cup \cC^-\right \}.
\end{displaymath}
By definition,  $\cA$ has a split if and only if there is $\langle \cB,\cC\rangle \in \cF(\cA)$ with $\cB\cap \cC=\emptyset$. It is also clear that $\cF(\cA)$ is not empty, since $\langle \cA,\cA\rangle \in \cF(\cA)$.

\begin{lemma}[{\cite[Lemma 2.9]{how-to-split}}]\label{lm:remove}
Assume that $\cA\subset \zo$ is a maximal antichain, and $\langle \cB,\cC\rangle \in \cF(\cA)$. Then for each $Y\in \cB\cap \cC$ we have  either $\langle \cB\setminus \{Y\},\cC\rangle \in \cF(\cA)$ or $\langle \cB,\cC \setminus \{Y\}\rangle \in \cF(\cA)$.
\end{lemma}
\begin{proof}
If $\langle \cB,\cC \setminus \{Y\}\rangle \not\in \cF(\cA)$ then there is a
$X < Y$ such that $X \notin \blw{(\cC\setminus \{Y\})}$. Similarly, if
$\langle \cB\setminus \{Y\},\cC\rangle \not\in \cF(\cA)$ then there is a $Z > Y$ such that $Z\notin \abv{(\cB\setminus \{Y\})}$.

It holds that $X < Y < Z$. Let $i, j$ be such that $x_i = 0, y_i = 1$ and $y_j = 0, z_j = 1$. Consider $T = Y^{\{i,j\}}$ obtained from $Y$ by flipping the values of $y_i$ and $y_j$.   As $T$ and $Y$ are not comparable and ${\cal A}$ is a maximal antichain, it also holds that $T\in (\cB\setminus \{Y\})^+\cup (\cC\setminus \{Y\})^-$. If $T \ge Y'$ for some $Y'\in \cB\setminus \{Y\}$ then $Y'<Z$,  contradicting $Z \notin \abv{(\cB\setminus \{Y\})}$. If $T \le Y'$ for some $Y'\in \cC\setminus \{Y\}$ then $X<Y'$, contradicting $X \notin \blw{(\cC\setminus \{Y\})}.$
\end{proof}
\noindent The theorem follows by repeated applications of Lemma~\ref{lm:remove} for $\langle A, A \rangle \in \mathcal{F}(A)$. \end{proof}
The  trivial example of one-element antichains (except 0 and 1) shows that the theorem does not hold in general.

\medskip
\begin{remark}
In the preprint \cite{Graham} it was discussed in detail how one can construct ABM functions from maximal antichains in $\zo$ (while the notion of ABM function was not used), but the result was never properly published before.
\end{remark}

\bigskip\noindent
The following process is a more direct construction of a split of a maximal antichain. The analogous claim holds for $\blw$.

\begin{theorem}\label{t-ABM-split+}
Let $\cA\subseteq\zo$ be a maximal antichain, and $\cT\subseteq \cA$ be a minimal subset such that $\abv(\cT) =\abv(\cA)$. Then $(\cT,\cA\setminus\cT)$ is a split of $\cA$.
\end{theorem}
\begin{proof}
Define $\cF=\cA\setminus\cT$, and assume for a contradiction that $\blw(\cF) \subsetneq \blw(\cA)$. Let $\cG=\maxl (\blw(\cA) \setminus \blw(\cF))$ be the set of maximal vectors in the difference.
Consider a $G \in {\cal G}$. Then, by the definition of ${\cal G}$, there is a $T \in {\cal T}$ such that $G < T$. Let $i$ be the value for which
$T = G^{\{i\}}$. By the minimality of ${\cal T}$ there is an $H$ such that $H\in \minl (\abv(\cA) \setminus \abv(\cT\setminus\{T\}))$.  By the minimality of $H$ there is a $j$ such that $H = T^{\{j\}}$.

We show that $X = T^{\{i, j\}}$ cannot exist, as considering each of the following possibilities contradict the definition of $G$ and $H$:
\begin{itemize}
\item $X \in \cF^-$: then  $G < X$ implies $G\in \blw(\cF)$,
\item $X \in \blw(\cA) \setminus \blw(\cF)$:  then $G < X$ implies that $G$ is not maximal in this set,
\item $X \in \cT^+$: then  $T \neq X < H$ implies $H\in \abv(\cT\setminus\{T\})$,
\item $X \in \abv(\cA) \setminus \abv(\cT\setminus\{T\})$: then $H > X$
    implies $H$ is not minimal in this region.
\end{itemize}
This finishes the proof.
\end{proof}



\subsection{A characterization of splits}

Theorem \ref{t-ABM-split+}
provides a description for a nonempty subfamily of all possible splits of a maximal antichain.
The
first proof of Theorem \ref{tm:AEG1}, described in detail in
\cite{Graham}, used yet another idea, the application of linear orders on the levels of $\zo.$ Here we develop this idea further, and use it to provide a complete constructive characterization of all possible splits of a maximal antichain.
To arrive at this result, we need additional notions and notation.

\begin{definition}
For an antichain $\cA$, a (tri)partition $\cA=\cA_1\cup\cA_2\cup\cA_3$ is a $3$-{\em split} if $\abv(\cA_1)=\abv(\cA)$ and $\cA_1$ is minimal for this property, and $\blw(\cA_3)=\blw(\cA) $ and $\cA_3$ is minimal for this property.
\end{definition}
In this section only, we use the term \textbf{$2$-split} for the original split notion.  Adding the two blocks of any partition of $\cA_2$ to $\cA_1, \cA_3$ one gets a $2$-split. While we need the above notion only for maximal antichains, we formulate our subsequent results, for the sake of generality, for (not necessarily maximal) antichains,  whenever it is possible.

Let $\cA\subseteq\zo$ be an antichain. For a vector $X\in \zo$ we define its \textbf{up-} and \textbf{down-trace} in $\cA$ by
$$
\sigma_X^+(\cA)=\cA \cap \{X\}^+ =\{A\in\cA\mid X\leq A\}
$$
and
$$
\sigma_X^-(\cA)=\cA \cap \{X\}^-=\{A\in\cA\mid A\leq X\}.
$$
We have $\sigma_X^-(\cA)\neq\emptyset$ for all $X\in \abv(\cA)$, and $\sigma_X^+(\cA)\neq\emptyset$ for all $X\in \blw(\cA)$.

Let us also introduce the \textbf{up--}  and \textbf{down-boundary} of the antichain $\cA$,
\[ \delta^+(\cA)=\minl(\abv(\cA)), \]
\[\delta^-(\cA)=\maxl(\blw(\cA)).\]
Now we have the equalities:
\begin{equation}\label{e-UD}
\begin{aligned}
\abv(\cA) &=\delta^+(\cA)\cup \abv(\delta^+(\cA)) ~~~\text{ and }~~~ \\ \blw(\cA)&=\delta^-(\cA)\cup \blw(\delta^-(\cA)).
\end{aligned}
\end{equation}
We say that a family $\cS\subseteq \zo$ is {\em uniform} if $|X|=|Y|$ for all $X,Y\in\cS$.

\begin{lemma}\label{l-min-max-uniform}
For all antichains $\cA$, and sets $X\in \delta^+(\cA)$ and $Y\in \delta^-(\cA)$ the subfamilies $\sigma_X^-(\cA)$ and $\sigma_Y^+(\cA)$ of $\cA$ are uniform.
\end{lemma}
\proof
Assume for a contradiction that for some $A,B\in \sigma_X^-(\cA)$ we have $|A|<|B|<|X|$. Then for some $i\in [n]$ with $b_i=1$ and $a_i=0$ we have both $|A^{i}|<|X|$ and $A^{i}\in \abv(\cA)$, contradicting the minimality of $X$ in $\abv(\cA)$. We can prove the claim analogously for the case of $Y\in \delta^-(\cA)$.
\qed

For vectors $X\in\delta^+(\cA)$ and $Y\in\delta^-(\cA)$ we denote by $i(X)$ and $i(Y)$ the (Hamming) weight of the vectors in the uniform hypergraphs $\sigma_X^-(\cA)$ and $\sigma_Y^+(\cA)$, respectively. This notation makes sense due to Lemma \ref{l-min-max-uniform}.

\begin{lemma}\label{l-min-max-card}
	For all antichains $\cA$, and vectors $X\in \delta^+(\cA)$ and $Y\in \delta^-(\cA)$ we have $i(X)=|X|-1$ and $i(Y)=|Y|+1$.
\end{lemma}
\begin{proof}
Follows the same way as in the proof of the previous Lemma.
\end{proof}

\medskip\noindent
Now we can formulate the construction for the characterization result.

\begin{definition} \label{def:lin}
Let $\prec_i$ be linear orders on the vectors of $\zo$ of (Hamming) weight $i$ for
$i=0,...,n$. For a vector $X\in\delta^+(\cA)$ let $\varphi(X)\in\sigma_X^-(\cA)\subseteq \cA$ be the unique $\prec_{i(X)}$-minimal vector in its non-empty down-trace, while for $Y\in\delta^-(\cA)\subseteq \cA$ let $\gamma(Y)\in\sigma_Y^+(\cA)$ be the unique $\prec_{i(Y)}$-maximal vector in its non-empty up-trace.
Finally, we define two subfamilies of the antichain $\cA$ by
$$
\cA_L=\{\varphi(X)\mid X\in \delta^+(\cA)\} ~~~\text{ and }~~~ \cA_R=\{\gamma(Y)\mid Y\in \delta^-(\cA)\}.
$$
\end{definition}
\noindent As we show in the remainder of this section, all ABM functions having a given maximal antichain $\cA$ as their boundary arise using this construction.

\begin{theorem}\label{t-2-splits}
    An ABM function has boundary $\cA$ iff it is determined by a $3$-split obtained using the construction of Definition~\ref{def:lin} for some linear orders $\prec_i$, $i\in [n]$.
\end{theorem}

We need a few technical lemmas.

\begin{lemma}\label{l-LR-empty}
For every \textbf{maximal} antichain $\cA$ and linear orders $\prec_i$, $i=0,...,n$ we have
$$
\cA_L\cap \cA_R=\emptyset.
$$
\end{lemma}
\begin{proof}
Assume for a contradiction that there exists a vector $E\in\cA_L\cap \cA_R$. Thus, for some $X\in\delta^+(\cA)$ and $Y\in\delta^-(\cA)$ we have $\varphi(X)=E=\gamma(Y)$, implying e.g., $X > E\ > Y$.

By Lemma \ref{l-min-max-card} we must have $|X|=|E|+1$ and $|Y|=|E|-1$. Thus we can assume w.l.o.g. that
$$
X=E^{u} ~\text{ and }~ E=Y^{v} \quad\text{ for some indices with }~ e_u=0 ~\text{and}~ y_v=0.
$$
Let us then consider the set $F=Y^{u}$.

Since $\cA$ is maximal, we have only three possibilities for $F$: either $F\in \cA$ or $F\in \abv(\cA)$ or $F\in \blw(\cA)$.

Consider first the case of $F\in \cA$:
We have $F\neq E$, $\sigma_X^-(\cA)\cap \sigma_Y^+(\cA)\supseteq \{E,F\}$, and $i(X)=i(Y)=|E|=|F|=i$ for some integer $i$. Then, by the definitions of $\varphi(X)$ and $\gamma(Y)$ we must have both $E\prec_i F$ and $F\prec_i E$,
a contradiction proving our claim.

Assume next that $F\in \abv(\cA)$: In this case we must have a set $A\in\cA$ such that $A< F$. Consequently, $A^{v}\in \abv(\cA)$. Since $A^{v}< X$, $X$ would not be minimal in $\abv(\cA)$ contradicting that $X\in\delta^+(\cA)$.

Finally, if $F\in \blw(\cA)$ we get a similar contradiction with the maximality of $Y$.
\end{proof}
\vspace{-.5cm}

\begin{example}\label{ex:trivi}
The next trivial example shows that the maximality assumption on the antichain $\cA$ in the above claim is essential. Indeed, consider $n=8$, let $\bz\in \{0,1\}^8$ be full zero vector. In the following list the superscripts denote the flipped bits. Consider the set $\cA=\{\bz^{1,2},\bz^{3,4},\bz^{5,6},\bz^{7,8}\}.$ Then $\cA_L=\cA_R=\cA.$
\end{example}

\begin{lemma}\label{l-LR-cover}
For every antichain $\cA$ and linear orders $\prec_i$, $i=0,...,n$ the partition $\cA=\cA_L\cup (\cA\setminus (\cA_L\cup\cA_R))\cup \cA_R$ is a $3$-split.
\end{lemma}
\begin{proof}
By the definition $\abv(\cA_L) \supseteq \delta^+(\cA)$ and $\blw(\cA_R) \supseteq \delta^-(\cA)$ follows, implying by equations \eqref{e-UD} that we have $\abv(\cA_L)= \abv(\cA)$ and $\blw(\cA_R)= \blw(\cA)$. The minimality of $\cA_L$ and $\cA_R$ comes directly from the definition of those sets.
\end{proof}

\bigskip\noindent  Continuing  our reasoning, we can associate two hypergraphs to each antichain $\cA$,
$$
\Hs_L(\cA) ~=~ \{\sigma_X^-(\cA)\mid X\in \delta^+(\cA)\} \subseteq 2^\cA \quad\text{ and }\quad \Hs_R(\cA) ~=~ \{\sigma_Y^+(\cA)\mid Y\in\delta^-(\cA)\}\subseteq 2^\cA
$$

For a hypergraph $\Hs\subseteq 2^{\cA}$ we denote by $\Hs^d=\minl \{T\subseteq \cA\mid T\cap H\neq\emptyset ~\forall H\in\Hs\}$, and call it the \emph{dual} of $\Hs$, the family of all minimal transversals to $\Hs$ (``dual'' because if $\Hs$ is an antichain then we have $(\Hs^d)^d=\Hs$.) Note that if we have a tri-partition  $\cA=\cA_1\cup\cA_2\cup\cA_3$ of the antichain $\cA$ such that     $\abv(\cA_1)=\abv(\cA)$ and $\blw(\cA_3)=\blw(\cA)$, then $\cA_1$ must be a transversal to $\Hs_L(\cA)\subseteq 2^\cA$ and $\cA_3$ must be a transversal to $\Hs_R(\cA)\subseteq 2^\cA$.
Furthermore, if $\cA_1$ and $\cA_3$ are minimal for this property, that is $\cA=\cA_1\cup\cA_2\cup\cA_3$ is a $2$-split, then necessarily we have $\cA_1\in \left(\Hs_L(\cA)\right)^d$, and $\cA_3\in \left(\Hs_R(\cA)\right)^d$. On the other hand, not every pair of minimal transversals $\cA_1\in \left(\Hs_L(\cA)\right)^d$, and $\cA_3\in \left(\Hs_R(\cA)\right)^d$ induce a tri-partition of $\cA$, since $\cA_1$ and $\cA_3$ may intersect. Nevertheless, we can prove the following statement:

\begin{lemma}\label{l-universal}
Let $\cA$ be an antichain, and $\cA=\cA_1\cup\cA_2\cup\cA_3$ be $3$-split. Then there exists linear orders $\prec_i$ over the subsets of size $i$, $i=0,...,n$, such that $\cA_L=\cA_1$ and $\cA_R=\cA_3$.
\end{lemma}

\begin{proof}
Let us first create a directed graph whose vertices are the sets of the antichain $\cA$. For each $X\in \delta^+(\cA)$ such that $\sigma_X^-(\cA)\not\subseteq \cA_1$ consider all pairs of vectors $E\in \sigma_X^-(\cap)\cap \cA_1$ and $F\in \sigma_X^-(\cA)\setminus \cA_1$, and add the arc $(E,F)$ to the set of directed arcs. (Recall from the above comments that that
$\sigma_X^-(\cA)\cap\cA_1\neq\emptyset$ for all $X\in\delta^+(\cA)$.)
Similarly, for all $Y\in\delta^-(\cA)$ such that $\sigma_Y^+(\cA)\not\subseteq \cA_3$ consider all pairs of vectors $E\in\sigma_Y^+(\cA)\setminus \cA_3$ and $F\in \sigma_Y^+(\cA)\cap\cA_3$, and add the arc $(E,F)$ to the set of directed arcs.

Partitioning the vectors of $\cA$ into three groups, left $\cA_1$, right $\cA_3$ and the vectors in $\cA_2$ in the middle. Then all of the arcs we introduced above are between these groups, going from left to right. Thus, the directed graph we defined over $\cA$ is acyclic. Now let us define $\prec_i$ (for $i=0,...,|V|$) as a linear extension of the acyclic subgraph induced by the vectors of $\cA$ of (Hamming) weight $i$.

Since $\cA$ is transversal to $\Hs_L(\cA)$, the $\prec_i$ smallest vectors in each $\sigma_X^-(\cA)$, $X\in \delta^+(\cA)$ belong to $\cA_1$. Furthermore, since $\cA_1$ is a minimal transversal, for each $S\in\cA_1$ there exists a vector $X\in\delta^+(\cA)$ such that $\cA_1\cap\sigma_X^-(\cA)=\{S\}$, proving that $\cA_L=\cA_1$. Analogous arguments with $\Hs_R(\cA)$ and $\cA_3$ prove that $\cA_R=\cA_3$.
\end{proof}

Note that every split of a maximal antichain $\cA$ arises from a $3$-split $\cA=\cA_1\cup\cA_2\cup\cA_3$ by splitting $\cA_2$ arbitrarily.

\begin{proof}[Proof of Theorem \ref{t-2-splits}]
    Follows by Lemmas \ref{l-LR-cover} and \ref{l-universal}.
\end{proof}

Note that the above relation is not one-to-one. The same ABM function may arise from different $2$-splits, and the same $2$-split may arise from different linear orders $\prec_i$, $i\in V$.

\junk{
\begin{problem}
It is an interesting open problem if the $3$-splits of a given maximal antichain could be generated sequentially in incremental $poly(2^n)$ time, see \cite{LLR,JYP}, or for a less known example see \cite{kiraly}. An (almost?) equivalent problem is the following: Given $G_k=([n],E_k)$, $k=1,...,m$ acyclic directed graphs such that any two together is not acyclic. Question: Is there a linear order $\prec$ on $[n]$ which is not a linear extension of any of the directed graphs? Can we decide this in $poly(m,n)$ time?
\end{problem}
    }

\section{ABM functions from monotone Boolean functions}\label{sec:boundarygraph}

In this section we describe  a method to generate ABM functions from any given monotone Boolean function. The procedure is also useful for finding an ABM function that is ``close'' to the  monotone Boolean function.

First we state a useful property of boundaries of monotone functions. For a subset $\cS \subseteq \zo$, an antichain $\cA \subseteq \cS$ is \textbf{$\cS$-maximal} if it has no antichain superset in $\cS$.
\begin{prop} \label{pro:b}
Let $f$ be a monotone Boolean function and $\cA \subseteq B(f)$ be a $B(f)$-maximal antichain. Then $\cA$ is a maximal antichain in $\zo$.
\end{prop}
\begin{proof}
Assume $\cA \cup \{X\}$ is an antichain and \emph{w.l.o.g} $f(X) = 1$. Then $X \not\in \mi (f)$ and so there is a $Y \in \mi (f)$ such that $Y < X$. As $Y \not\in A$ there is a $Z \in \cA$ which is comparable to $Y$. But then it must be the case that $Z < Y$. So $Z < X$, and $\cA \cup \{X\}$ is not an antichain.
\end{proof}
\noindent
Note that $B(f)$ has the property that every $X \not\in B(f)$ is comparable to some element of $B(f)$. The proposition above does not hold for such sets in general. For example, every $X \in \{0, 1\}^2$ is comparable to some element of $\{00, 01\}$, and $\{01\}$ is a $\{00, 01\}$-maximal antichain, but $\{01\}$ is not a maximal antichain in $\{0, 1\}^2$.

\begin{theorem}\label{lm:making-ABM}
For every monotone Boolean function $f$ there is an ABM function $g$ such that $B(g) \subseteq  B(f)$.
\end{theorem}
\begin{proof}
Consider a $B(f)$-maximal antichain $\cA$. It is a maximal antichain in $\zo$ by Proposition~\ref{pro:b}.
Now apply Lemma~\ref {lm:remove} to $\langle \cA,\cA\rangle$ to get a split $\langle \cB, \cC\rangle$. The monotone function $g$ with $\mi (g) = \cB$ satisfies the requirements.
\end{proof}

We now turn to properties of the \textit{boundary graphs} of monotone Boolean functions. These will provide explicit constructions of ABM functions from non-ABM monotone functions.

\begin{lemma}\label{lm:enzo}
Let $f$ be a monotone, but non-ABM Boolean function, and let  $X \in \ma (f)$, $Y \in \mi (f)$ be such that $X \prec Y$.
Then the monotone Boolean functions
$$
f^X(A)=
    \begin{cases} f(A)  & \text{if } A\ne X  \\
        \ 1 & \hbox{if } A=X
    \end{cases}
    \qquad\quad\textrm{and} \qquad\quad
    f_Y(A)=
    \begin{cases} f(A)  & \text{if } A\ne Y  \\
        \ 0 & \hbox{if } A=Y
    \end{cases}
$$
have the following properties:
\begin{description}
\item {\rm (i)} $\ma (f^X) \subseteq \ma (f) \setminus \{X\}$,
\item{\rm (ii)} $\mi (f^X) \subseteq (\mi(f) \setminus \{Y\}) \cup \{X\}$,
\item{\rm (iii)} $B^I(f^X) \supseteq B^I(f) \cup \{X\}$,
\item {\rm (iv)} $\mi(f_Y) \subseteq \mi(f) \setminus \{Y\}$,
\item {\rm (v)} $\ma(f_Y) \subseteq (\ma(f) \setminus \{X\}) \cup \{Y\}$,
\item {\rm (vi)} $B^I(f_Y) \supseteq B^I(f) \cup \{Y\}$,
\item {\rm (vii)} both transformations decrease the size of the boundary and the number of comparable pairs.
\end{description}
In the first case  $X$ is \textbf{lifted up} and in the second case $Y$ is \textbf{pushed down}.
\end{lemma}
\begin{proof}
Statements (ii) and (v) are trivial due to the definitions. Claims (i), (iii), (iv) and (vi) are symmetric, therefore we prove only (i) and (iii). For (i) assume that there is a new maximal false element $A$ in $\ma (f^X)$ which was not maximal false for $f$. Therefore $A < X < Y$. Assume that $A = X^{(i)}$.
Then $B = Y^{(i)}$ is false by the minimality of $Y$, and $A < B$. Thus $A \not\in \ma (f^X)$. For (iii) we need to show that $X$ becomes an isolated boundary point. First, $X \in \mi (f^X)$ as every $Y < X$ is false. Every
$Z \in \mi(f)$ covering $X$ is not minimal anymore, so $X$ is incomparable to the rest of $\mi (f^X)$. Also, $X$ is incomparable to the rest of $\ma (f)$, so it incomparable to $\ma (f^X)$ as well. Claim (v) follows by noting that one point involved in a comparable pair is eliminated and no new boundary points are introduced.
\end{proof}
\begin{figure}[H]
\begin{subfigure}[t]{.3\textwidth}
\begin{center}
\begin{tikzpicture}
\tikzstyle{vertex}=[draw,circle,minimum size=6,inner sep=0]
\draw [rounded corners,fill=gray!30!white] (.5,.7) rectangle (3.5,2.3);
\node[vertex] (v1) at (2,0) {};
\node[vertex] (v2) at (1,1) {};
\node[vertex] (v3) at (2,1) {};
\node[vertex] (v4) at (3,1) {};
\node[vertex,fill=black] (v5) at (1,2) {};
\node[vertex,fill=black] (v6)at (2,2) {};
\node[vertex,fill=black] (v7) at (3,2) {};
\node[vertex,fill=black] (v8) at (2,3) {};
\draw[thick] (v1) -- (v2);
\draw[thick] (v1) -- (v3);
\draw[thick] (v1) -- (v4);
\draw[thick] (v2) -- (v5);
\draw[thick] (v2) -- (v6);
\draw[thick] (v3) -- (v5);
\draw[thick] (v3) -- (v7);
\draw[thick] (v4) -- (v6);
\draw[thick] (v4) -- (v7);
\draw[thick] (v5) -- (v8);
\draw[thick] (v6) -- (v8);
\draw[thick] (v7) -- (v8);
\draw[thick,->] (.2,.7) -- (.9,.9);
\end{tikzpicture}
\end{center}
\caption{A push-down operation}
\end{subfigure}
\begin{subfigure}[t]{.3\textwidth}
\begin{center}
\begin{tikzpicture}
\tikzstyle{vertex}=[draw,circle,minimum size=6,inner sep=0]
\draw [rounded corners,fill=gray!30!white] (.5,.7) -- (3.5,.7)--(3.5,2.5).. controls (2,1.5) .. (.5,1.3)--(.5,.7);controls (2,1.5) .. (.5,1.3)--(.5,.7); \node[vertex] (v1) at (2,0) {};
\node[vertex,fill=black] (v2) at (1,1) {};
\node[vertex] (v3) at (2,1) {};
\node[vertex] (v4) at (3,1) {};
\node[vertex,fill=black] (v5) at (1,2) {};
\node[vertex,fill=black] (v6)at (2,2) {};
\node[vertex,fill=black] (v7) at (3,2) {};
\node[vertex,fill=black] (v8) at (2,3) {};
\draw[thick] (v1) -- (v2);
\draw[thick] (v1) -- (v3);
\draw[thick] (v1) -- (v4);
\draw[thick] (v2) -- (v5);
\draw[thick] (v2) -- (v6);
\draw[thick] (v3) -- (v5);
\draw[thick] (v3) -- (v7);
\draw[thick] (v4) -- (v6);
\draw[thick] (v4) -- (v7);
\draw[thick] (v5) -- (v8);
\draw[thick] (v6) -- (v8);
\draw[thick] (v7) -- (v8);
\draw[thick,->] (3.7,2.3) -- (3.1,2.1);
\end{tikzpicture}
\end{center}
\caption{A lift-up operation}
\end{subfigure}
\begin{subfigure}[t]{.3\textwidth}
\begin{center}
\begin{tikzpicture}
\tikzstyle{vertex}=[draw,circle,minimum size=6,inner sep=0]
\draw[fill=gray!30!white,rotate around={115:(2,1.5)}] (2,1.5) ellipse (6pt and 50pt);
\node[vertex] (v1) at (2,0) {};
\node[vertex,fill=black] (v2) at (1,1) {};
\node[vertex] (v3) at (2,1) {};
\node[vertex] (v4) at (3,1) {};
\node[vertex,fill=black] (v5) at (1,2) {};
\node[vertex,fill=black] (v6)at (2,2) {};
\node[vertex] (v7) at (3,2) {};
\node[vertex,fill=black] (v8) at (2,3) {};
\draw[thick] (v1) -- (v2);
\draw[thick] (v1) -- (v3);
\draw[thick] (v1) -- (v4);
\draw[thick] (v2) -- (v5);
\draw[thick] (v2) -- (v6);
\draw[thick] (v3) -- (v5);
\draw[thick] (v3) -- (v7);
\draw[thick] (v4) -- (v6);
\draw[thick] (v4) -- (v7);
\draw[thick] (v5) -- (v8);
\draw[thick] (v6) -- (v8);
\draw[thick] (v7) -- (v8);
\end{tikzpicture}
\end{center}
\caption{An ABM function}
\end{subfigure}
\caption{White vertices are false, black vertices are true. The gray area is the boundary.}
\end{figure}
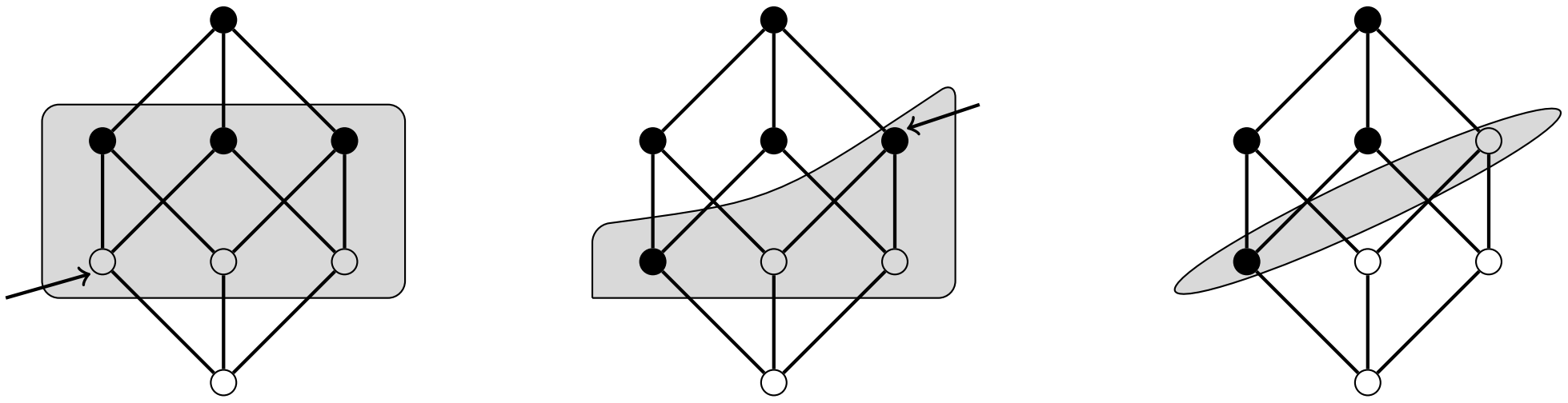

\medskip\noindent
This lemma is a strengthening of Lemma \ref{lm:remove}
and Theorem~\ref{lm:making-ABM} follows by applying it repeatedly.  
The independent sub-boundary grows during the process, and an ABM function is obtained when the whole boundary becomes independent.
This proof of Theorem~\ref{lm:making-ABM} differs from the previous two in that the process only needs to consider the boundary. As discussed in Section~\ref{closest}, this is an advantage from the algorithmic point of view.

\bigskip\noindent
The following is a useful consequence.
\begin{corollary} \label{lm:tav7}
Let $f$ be a monotone function such that $G_f$ has a vertex cover of size $v$. Then there is an ABM function $g$ such that $\|f, g\| \le v$.
\end{corollary}

\begin{proof}
Applying the lift up or push down operations to the points in the vertex cover
results in an ABM function. If after some steps a point in the vertex cover is
eliminated from the boundary then the edges incident to it are eliminated as well, so the corresponding step can be skipped.
\end{proof}


\section{The number of the ABM Boolean functions}\label{counting}
In this section we determine the asymptotic logarithm of the number of $n$-variable ABM functions. Recall that  $M(n)$ is the number of $n$-variable monotone functions (or, equivalently, the number of antichains)  and $ABM(n)$ is the number of $n$-variable ABM functions. Clearly $ABM(n) < M(n)$. The construction mentioned in the introduction shows that $M(n-1).$

It is a basic result of Kleitman \cite{kleitman}) that
\begin{equation}
{n \choose {\lfloor n/2 \rfloor}} \le \log M(n) \le (1 + o(1)) \cdot {n \choose {\lfloor n/2 \rfloor}}. \label{eq:ko}
\end{equation}
Korshunov~\cite{K} determined the asymptotics for $M(n)$.

Let $MA(n)$ be the number of \textit{maximal antichains}. Then by
Theorem~\ref{lm:making-ABM} it holds that $MA(n) \le ABM(n)$.
It was shown by Ilinca and Kahn~\cite{Il} that
\begin{equation}\label{eq:IK}
{n-1 \choose {\lfloor n/2 \rfloor}} \le \log MA(n) \le (1 + o(1)) \cdot {n-1 \choose {\lfloor n/2 \rfloor}},
\end{equation}
and thus
\[ \frac{\log MA(n)}{ \log M(n)} \to \frac{1}{2}\]
as $n \to \infty$. As $MA(n) \le ABM(n) \le M(n)$, this raises the question of where is $ABM(n)$ located between the two quantities? The following result answers this question.  The proof uses Korshunov's structural results on monotone functions to show that ABM functions are dense in the space of monotone functions with respect to the Hamming distance.

\noindent


\begin{theorem}\label{th:ABMnumber}
\begin{displaymath}
\log ABM(n) \sim \log M(n).
\end{displaymath}
\end{theorem}

\bigskip\noindent
We start with results of Korshunov on the structure of almost all monotone Boolean functions. Let $E^{n,k}$ be the set of elements of $\zo$ of weight $k$. Given a set $\cA \subseteq E^{n,k}$, consider the undirected graph $G_A$ with edges corresponding to having Hamming distance 2 in $\zo$. A \emph{bundle} of $\cA$ is a connected component of this graph.

Let first $n$ be \textbf{even}. Consider the following properties of $n$-variable monotone functions:
\begin{enumerate}[{\rm({a}1)}]
\item $\mi (f) \subseteq E^{n,n/2-1} \cup E^{n,n/2} \cup E^{n,n/2+1}$,
\item $\left||\mi (f) \cap E^{n,n/2}| - \frac{1}{2} {n \choose n/2}\right| \le n 2^{n/2}$,
\item $|\mi (f) \cap E^{n,n/2-1}| \le 2^{n/2}$, the bundles of $\mi (f) \cap E^{n,n/2-1}$ are of size at most two and there are at most $n^4$ bundles,
\item  $|\mi (f) \cap E^{n,n/2+1}| \le 2^{n/2}$, the bundles of $\mi (f) \cap E^{n,n/2+1}$ are of size at most two and there are at most $n^4$ bundles,
\item  $f(x) = 1$ for every $x$ of weight at least $n/2 + 2$.
\end{enumerate}

\begin{theorem} [Korshunov~\cite{K}]\label{th:K1}
For $n$ even, almost all $n$-variable monotone functions have properties a1-a5.
\end{theorem}
\noindent
Let now $n$ be \textbf{odd}. Consider the following properties of $n$-variable monotone functions:
\begin{enumerate}[{\rm ({b}1)}]
\item  $\mi (f) \subseteq E^{n,(n-3)/2} \cup E^{n,(n-1)/2} \cup E^{n,(n+1)/2}$,

\item  $\left||\mi (f) \cap E^{n,(n-1)/2}| - \frac{1}{2} {n \choose (n-1)/2}\right| \le n 2^{n/2}$,

\item  $|\mi (f) \cap E^{n,(n-3)/2}| \le 2^{n/2}$, the bundles of $\mi (f) \cap E^{n,(n-3)/2}$ are of size at most two and there are at most $n^4$ bundles,

\item  $|\mi (f) \cap E^{n,(n+1)/2}| \le 2^{n/2}$, the bundles of $\mi (f) \cap E^{n,(n+1)/2}$ are of size at most two and there are at most $n^4$ bundles,

\item $f(x) = 1$ for every $x$ of weight at least $(n+3)/2$.
\end{enumerate}
\noindent
Let $n$ again be \textbf{odd}. Consider the following properties of $n$-variable monotone functions:
\begin{enumerate}[{\rm ({c}1)}]
\item $\mi (f) \subseteq E^{n,(n-1)/2} \cup E^{n,(n+1)/2} \cup E^{n,(n+3)/2}$,

\item $\left||\mi (f) \cap E^{n,(n+1)/2}| - \frac{1}{2} {n \choose (n+1)/2}\right| \le n 2^{n/2}$,

\item $|\mi (f) \cap E^{n,(n-1)/2}| \le 2^{n/2}$, the bundles of $\mi (f) \cap E^{n,(n-1)/2}$ are of size at most two and there are at most $n^4$ bundles,

\item $|\mi (f) \cap E^{n,(n+3)/2}| \le 2^{n/2}$, the bundles of $\mi (f) \cap E^{n,(n+3)/2}$ are of size at most two and there are at most $n^4$ bundles,

\item $f(x) = 1$ for every $x$ of weight at least $(n+5)/2$.
\end{enumerate}

\begin{theorem} [Korshunov~\cite{K}]\label{th:K2}
For $n$ odd, almost all $n$-variable monotone functions either have properties {\rm (b1)-(b5)} or {\rm (c1)-(c5)}.
\end{theorem}

Now we turn to the proof of Theorem~\ref{th:ABMnumber}.

\begin{proof}
The argument is based on Lemma~\ref{lm:enzo} combined with the structural information on the boundary graph of almost all monotone functions given by Korshunov. Thus we consider monotone functions for which $G_f$ has vertices on the three middle levels (in one of two ways if $n$ is odd), with bounds on the sizes at various levels described above.

\begin{lemma} \label{lm:vcov5}
For almost all $n$-variable monotone functions $f$, the graph $G_f$ has a vertex cover of size at most $4 \cdot 2^{n/2}$.
\end{lemma}

\begin{proof}
Consider first the case when $n$ is even. By duality, for almost all monotone functions properties (a1)-(a5) hold for $\ma (f)$ as well (with $f(x) = 0$ in (a5)). As the boundary points on the middle level are incomparable, the other boundary points form a vertex cover, and properties (a3) an (a4) imply the bound.

In the case when $n$ is odd, duality implies that either (b1)-(b5) or (c1)-(c5) holds for $\ma (f)$. If (b1)-(b5) holds for both $\mi (f)$ and $\ma (f)$ then the argument is the same as above, and similarly if (c1)-(c5) holds for both $\mi (f)$ and $\ma (f)$.

If  (b1)-(b5) holds for $\mi (f)$ and (c1)-(c5) holds for $\ma (f)$ then $\mi (f) \cap E^{n,(n-1)/2}$ and $\ma (f) \cap E^{n,(n+1)/2}$ form an independent set in $G_f$ as the maximum false points are on a higher level than the minimal true points. Thus the other boundary points again form a vertex cover.

Assume now that (c1)-(c5) holds for $\mi (f)$ and (b1)-(b5) holds for $\ma (f)$. In this case there could be many comparabilities between $\ma (f)$ and $\mi (f)$, but we show that this case cannot happen.
Consider $E^{n,(n+1)/2}$. This level has at most $2^{n/2}$ false points by (b4) and so it has at least
\begin{displaymath}
{n \choose {(n+1)/2}} -  2^{n/2}
\end{displaymath}
true points. In view of the upper bound \textit{c2} on the number of minimal true points on this level, at least
\begin{displaymath}
\frac{1}{2}{n \choose {(n+1)/2}} - (n+1) \cdot 2^{n/2}
\end{displaymath}
true points on this level are non-minimal. Each of these covers some true point in $E^{n,(n-1)/2}$. This, however, is not possible, as property \textit{c3} implies that there are at most $2^{n/2}$ true points in $E^{n,(n-1)/2}$, and those are covered by at most
$((n+1)/2) \cdot 2^{n/2}$ points in $E^{n,(n+1)/2}$.
\end{proof}

The existence of a small vertex cover of $G_f$ implies a bound on the number of changes to obtain an ABM function by Lemma~\ref{lm:enzo}.

\medskip\noindent
Lemmas~\ref{lm:vcov5} and ~\ref{lm:tav7} imply that almost all $n$-variable monotone functions can be obtained by changing an ABM function on at most $4 \cdot 2^{n/2}$ points.
Thus for sufficiently large $n$ it holds that
\begin{displaymath}
\frac{1}{2} \cdot M(n) \le ABM(n) \cdot {{2^n} \choose {4 \cdot 2^{n/2}}}
\end{displaymath}
and
\begin{displaymath}
 \log_2 ABM(n) \ge \log_2 M(n) - \log_2 {{2^n} \choose {4 \cdot 2^{n/2}}} - 1.
\end{displaymath}
But using (\ref{eq:ko}) it follows that
\begin{displaymath}
 \log_2 {{2^n} \choose {4 \cdot 2^{n/2}}} < \log_2 2^{n \cdot 4 \cdot 2^{n/2}} = n \cdot 2^{2 + (n/2)} = o(\log_2 M(n)).
\end{displaymath}
\end{proof}

\section{Approximating monotone Boolean functions with ABM functions} \label{sec:approx}

The results of Sections \ref{sec:boundarygraph} and \ref{counting} involve the distance of monotone functions from the closest ABM function. So far we obtained upper bounds on the distance by restricting changes to points in the boundary. Let us note that as the smallest vertex cover of a bipartite graph is at most the smaller of the sizes of the two sides, the results of Section \ref{sec:boundarygraph} imply the following.
\begin{corollary} \label{c-ABM-approx}
For every monotone Boolean function $f$ there exists an ABM-function $g$ such that $B(g)~\subseteq~ B(f)$ and
$$\|g,f\| ~\leq~ \min  (|\mi(f)|,|\ma(f)|).$$
\end{corollary}

\bigskip\noindent
We now consider the following question:
\textit{is a closest ABM function always obtainable by modifying only the points on the boundary?} As the following examples show, perhaps surprisingly, the answer is negative. We use set notation for the examples.

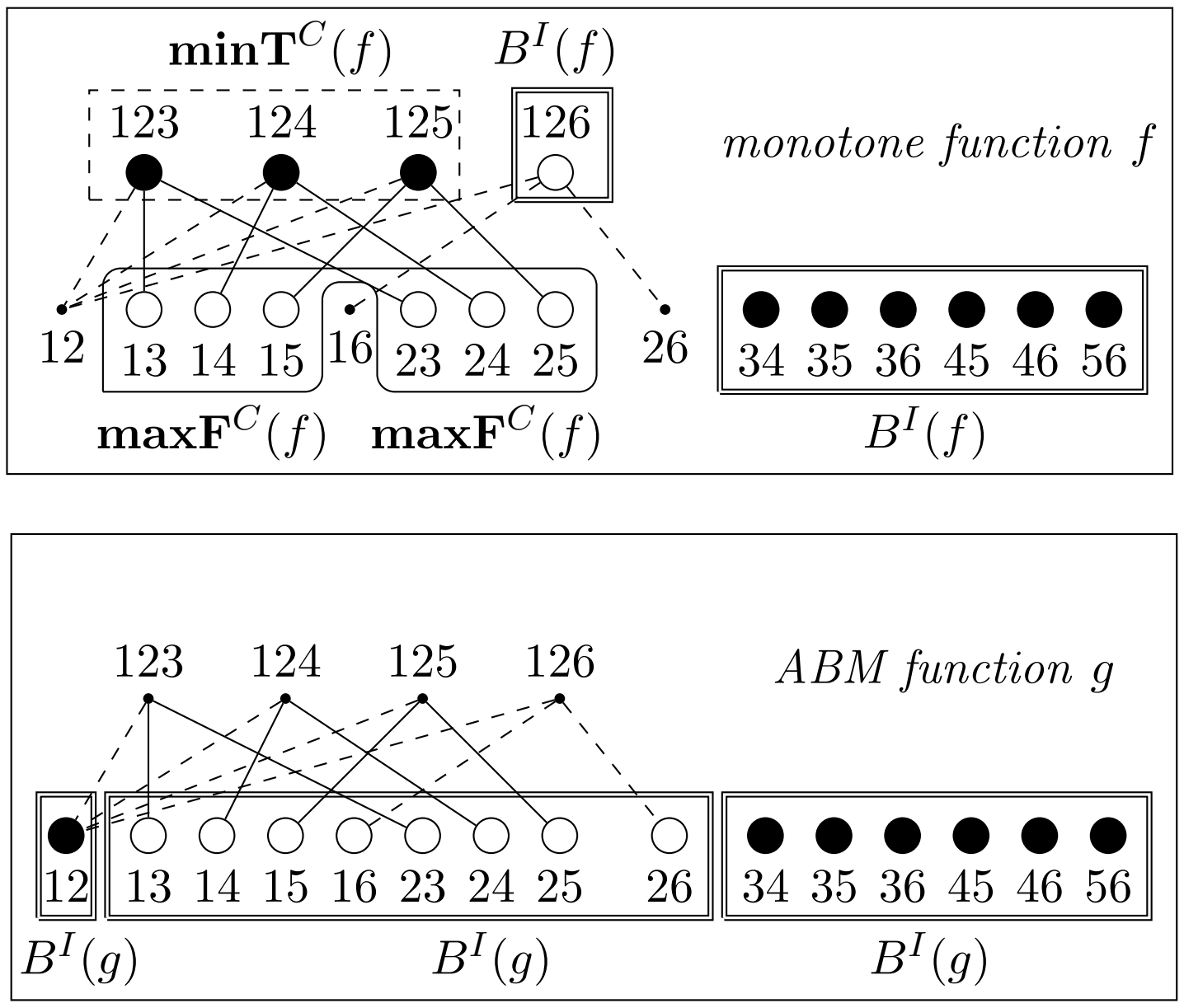
\begin{figure}[H]
\begin{center}
\begin{tikzpicture}[scale=1.1]
\tikzstyle{vertex}=[draw,circle,minimum size=8,inner sep=0]
\tikzstyle{vertex1}=[draw,circle,minimum size=2,fill=black,inner sep=0]
\draw (-.5,-1.2) rectangle (8,2.2);
\node at (6.3,1.2) {\textit{monotone function} $f$};
\node [vertex1] (p12) at (-.1,0) [label=south:{$12$}] {};
\node [vertex] (p13) at (.5,0) [label=south:{$13$}] {};
\node [vertex] (p14) at (1,0) [label=south:{$14$}] {};
\node [vertex] (p15) at (1.5,0) [label=south:{$15$}] {};
\node [vertex1] (p16) at (2,0) [label=south:{$16$}] {};
\node [vertex] (p23) at (2.5,0) [label=south:{$23$}] {};
\node [vertex] (p24) at (3,0) [label=south:{$24$}] {};
\node [vertex] (p25) at (3.5,0) [label=south:{$25$}] {};
\node [vertex1] (p26) at (4.3,0) [label=south:{$26$}] {};
\node [vertex,fill=black] (p34) at (5,0) [label=south:{$34$}] {};
\node [vertex,fill=black] (p35) at (5.5,0) [label=south:{$35$}] {};
\node [vertex,fill=black] (p36) at (6,0) [label=south:{$36$}] {};
\node [vertex,fill=black] (p45) at (6.5,0) [label=south:{$45$}] {};
\node [vertex,fill=black] (p46) at (7,0) [label=south:{$46$}] {};
\node [vertex,fill=black] (p56) at (7.5,0) [label=south:{$56$}] {};
\node [vertex,fill=black] (p123) at (.5,1) [label=north:{$123$}] {};
\node [vertex,fill=black] (p124) at (1.5,1) [label=north:{$124$}] {};
\node [vertex,fill=black] (p125) at (2.5,1) [label=north:{$125$}] {};
\node [vertex] (p126) at (3.5,1) [label=north:{$126$}] {};
\draw[rounded corners] (.2,-.6) -- (1.8,-.6) -- (1.8,.2) -- (2.2,.2) -- (2.2,-.6) -- (3.8,-.6) -- (3.8,.3) -- (.2,.3) -- (.2,-.6);
\draw[dashed] (.1,.8) -- (2.8,.8) -- (2.8,1.6) -- (.1,1.6) -- (.1,.8);
\draw[double] (3.2,.8) -- (3.9,.8) -- (3.9,1.6) -- (3.2,1.6) -- (3.2,.8);
\draw[double] (4.7,-.6) -- (7.8,-.6) -- (7.8,.3) -- (4.7,.3) -- (4.7,-.6);
\node at (1.5,1.9) {$\mi^C(f)$};
\node at (3.5,1.9) {$B^I(f)$};
\node at (6.2,-.9) {$B^I(f)$};
\node at (1,-.9) {$\ma^C(f)$};
\node at (3,-.9) {$\ma^C(f)$};
\draw[dashed] (p123) -- (p12);
\draw[dashed] (p124) -- (p12);
\draw[dashed] (p125) -- (p12);
\draw[dashed] (p126) -- (p12);
\draw[dashed] (p126) -- (p16);
\draw[dashed] (p126) -- (p26);
\draw (p123) -- (p13);
\draw (p123) -- (p23);
\draw (p124) -- (p14);
\draw (p124) -- (p24);
\draw (p125) -- (p15);
\draw (p125) -- (p25);
\end{tikzpicture}

\bigskip
\begin{tikzpicture}[scale=1.1][H]
\draw (-.5,-1.2) rectangle (8,2.2);
\node at (6.3,1.2) {\textit{ABM function} $g$};
\tikzstyle{vertex}=[draw,circle,minimum size=8,inner sep=0]
\tikzstyle{vertex1}=[draw,circle,minimum size=2,fill=black,inner sep=0]
\node [vertex,fill=black] (p12) at (-.1,0) [label=south:{$12$}] {};
\node [vertex] (p13) at (.5,0) [label=south:{$13$}] {};
\node [vertex] (p14) at (1,0) [label=south:{$14$}] {};
\node [vertex] (p15) at (1.5,0) [label=south:{$15$}] {};
\node [vertex] (p16) at (2,0) [label=south:{$16$}] {};
\node [vertex] (p23) at (2.5,0) [label=south:{$23$}] {};
\node [vertex] (p24) at (3,0) [label=south:{$24$}] {};
\node [vertex] (p25) at (3.5,0) [label=south:{$25$}] {};
\node [vertex] (p26) at (4.3,0) [label=south:{$26$}] {};
\node [vertex,fill=black] (p34) at (5,0) [label=south:{$34$}] {};
\node [vertex,fill=black] (p35) at (5.5,0) [label=south:{$35$}] {};
\node [vertex,fill=black] (p36) at (6,0) [label=south:{$36$}] {};
\node [vertex,fill=black] (p45) at (6.5,0) [label=south:{$45$}] {};
\node [vertex,fill=black] (p46) at (7,0) [label=south:{$46$}] {};
\node [vertex,fill=black] (p56) at (7.5,0) [label=south:{$56$}] {};
\node [vertex1,fill=black] (p123) at (.5,1) [label=north:{$123$}] {};
\node [vertex1,fill=black] (p124) at (1.5,1) [label=north:{$124$}] {};
\node [vertex1,fill=black] (p125) at (2.5,1) [label=north:{$125$}] {};
\node [vertex1] (p126) at (3.5,1) [label=north:{$126$}] {};
\draw[double] (-.3,-.6) -- (.1,-.6) -- (.1,.3) -- (-.3,.3) -- (-.3,-.6);
\draw[double] (.2,-.6) -- (4.6,-.6) -- (4.6,.3) -- (.2,.3) -- (.2,-.6);
\draw[double] (4.7,-.6) -- (7.8,-.6) -- (7.8,.3) -- (4.7,.3) -- (4.7,-.6);
\node at (6.2,-.9) {$B^I(g)$};
\node at (0,-.9) {$B^I(g)$};
\node at (3,-.9) {$B^I(g)$};
\draw[dashed] (p123) -- (p12);
\draw[dashed] (p124) -- (p12);
\draw[dashed] (p125) -- (p12);
\draw[dashed] (p126) -- (p12);
\draw[dashed] (p126) -- (p16);
\draw[dashed] (p126) -- (p26);
\draw (p123) -- (p13);
\draw (p123) -- (p23);
\draw (p124) -- (p14);
\draw (p124) -- (p24);
\draw (p125) -- (p15);
\draw (p125) -- (p25);
\end{tikzpicture}
\end{center}
\caption{Example 6.2: \textcircled{\ }=MAX-FALSE, \scalebox{3.5}{${}_\bullet$}=MIN-TRUE, \scalebox{.7}{$\bullet$}= not boundary} \label{fig2}
\end{figure}

\begin{exam}\label{ex:boros}
Consider $\{0,1\}^6$ and denote by $\cS$ the set of all pairs from the set $[3,6]:=\{3,4,5,6\}.$ We define the monotone Boolean function $f$ with its minimal true points as
$$\mi (f)=\{123, 124, 125\} \bigcup \cS.$$
(See Figure \ref{fig2}.) It is easy to see that then  $\ma (f)= \{13,14,15,23, 24,25,126\}.$ Furthermore, we have $ B^I(f)=\{126\}\cup \{\text{all pairs from\ } [3,6]\}$ Considering the comparability graph in the boundary is $\cA=\{123,124,125\}$ and $B=\{13,23,14, 24, 15,$ $25\}$ and the derived edges - we can see that we have three copies of the complete bipartite graph $K_{1,2}$. Therefore within the boundary we need at least three lift up /push down operations.

On the other hand, define the ABM function $h$ as $\mi (h)=\{12 \}\cup \cS$. Then $\ma (h)=\{1,2\}\times \{3,4,5,6\}$  that is eight different pairs. Finally $\|f,h\|= 2$ (the differences lay in $126$ and $12$: they were false in $f$ while true in $h.$ We should recognize that $126 \not\in B(h)$ and $12 \not\in B(f)$ and $12 \prec 126$ but it is not comparable to any other elements of $B^I(f).$
\end{exam}

\medskip\noindent
It is not hard to construct larger examples in similar manner. For example  consider again  $\{0,1\}^6.$  Denote $\cS$ the set of all triples from the set $[3,6]$ and let
$$
\quad \cZ:= \{ (1,2,i,j) : i,j \in [3,6], i\ne j, (i,j)\ne (5,6)\}
$$
\noindent Consider the following monotone function $f$:  the minimal true points of $\mi (f):= \cS \cup \cZ.$ Then it is not hard to check that within the boundary we need 5 lift up / push down operations to get an ABM function. Now define the ABM function $h$ with the following boundary: $\mi (h)= (125), (126), \binom{[3,6]}{3}.$ Then $\|f,h\|< 5.$

\bigskip\noindent
Even though the boundary is not sufficient for finding a closest ABM function, it turns out that the answer to the question formulated above is positive for an extended notion of the boundary. Recall that $B^I(f)$ denotes the antichain sub-boundary  of $f$ and $B^I(f) = B(f)$ iff $f$ is an ABM function. We introduce some new notations:
\begin{definition}
Let $B^C(f)= B(f)\setminus B^I(f),$ and let $\ma^C(f)$ and $\mi^C(f)$ be the two classes of non-isolated points in $G_f.$
\end{definition}
\begin{observation}
It is easy to see that any element of $\ma^C(f)$ is comparable with some elements of $\mi^C(f)$ and vice versa. Furthermore there exists no element $Y$ outside $B^C(f)$ such that it is between $X < Y < Z$ while $X\in \ma^C(f)$ and $Z\in \mi^C(f).$
\end{observation}
\noindent
Recall the notation $\delta^+(S) =\min \abv(S)\quad\text{and}\quad \delta^-(S)=\max \blw(S)$ for the up- and down-boundary of an antichain $S\subset \zo$.
\begin{definition}\label{def:extend}
Let $f$ be  a monotone function with $B(f)=\mi^C(f) \cup B^I(f) \cup \ma^C(f)$ boundary.  We define its {\rm \textbf{extended boundary}} $exB(f)$ as follows. Let
\begin{align*}
\Delta^+(f)&:=\Big \{ X\in \delta^+(\ma ^C(f)) \setminus \mi (f)\text{ and } \exists Y\in \mi^I(f) : Y \prec X\Big \}\\
\Delta^-(f)&:=\Big \{ X\in \delta^-(\mi ^C(f))\setminus \ma (f) \text{ and } \exists Y\in \ma^I(f) : X \prec Y \Big  \}
\end{align*}
Then the extended boundary is \hspace{1cm} $exB(f):=B(f)\cup \Delta^+(f) \cup \Delta^-(f). $ \qed
\end{definition}
\noindent
Thus $\Delta^+(f)$ contains the minimal points above $\ma ^C(f)$ that are not
minimal true points,  and they cover some minimal true points from the antichain sub-boundary. Analogously, $\Delta^-(f)$ contains the maximal points below $\mi ^C(f)$ what are not maximal false points,  and they are covered by some maximal false points from the antichain sub-boundary. It is easy to see that in the extended boundary there is no chain of length three.

In Example \ref{ex:boros} the set $\delta^-(\mi ^C(f))\setminus \ma (f) = \{12,16,26\}$ but $\Delta^-(f)=\{12\}.$ Furthermore,
\[
\Delta^+(f)=\left \{ \{i\} \cup H : i\in [1,2] \text{ and } H\in \binom{[3,6]}{2} \right \}.
\]

\medskip\noindent
Now we are ready to state one of the main results of our paper:
\begin{theorem}\label{th:maybe}
Let $f$ be a monotone Boolean function and $g$ be an ABM function. Then there exists an ABM function $h$ such that $B(h) \subseteq exB(f)$ and $\| h,f\| \le \|g,f\|.$
\end{theorem}

The proof consists of two parts. The first is a special case of the problem
and the second part reduces the general problem to the special case.

\subsection{A special case: $B^I(f)\subset B(g).$}

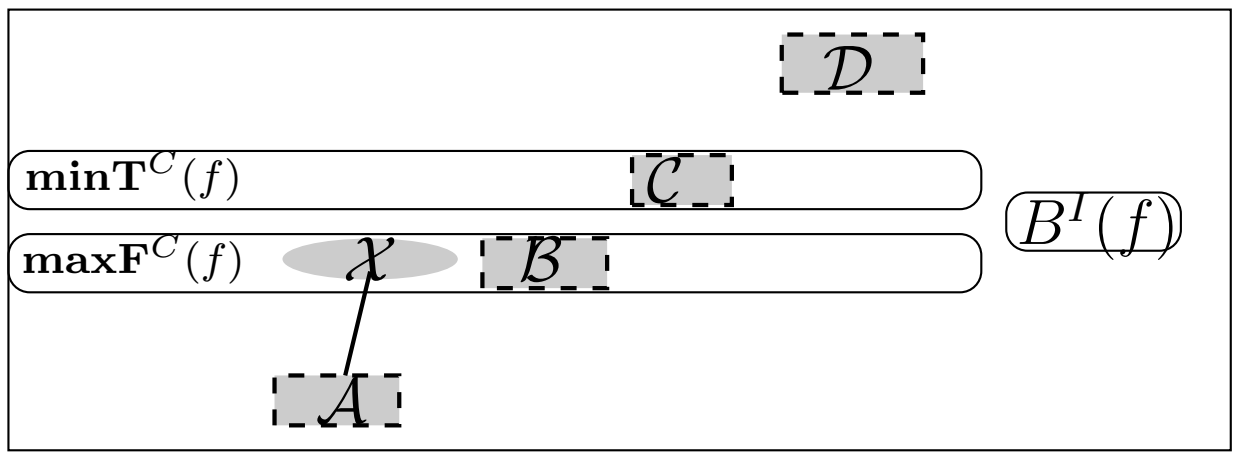
\begin{figure}
\begin{center}
\begin{tikzpicture}[scale=.55]
\draw (.3,.7) rectangle (15,6);
\node at (1.8,4) {$\scriptstyle\mi^C(f)$};
\node at (1.8,3) {$\scriptstyle\ma^C(f)$};
\draw [rounded corners,fill=white] (12.3,3.1) rectangle (14.4,3.8);
\node at (13.4,3.4) {\large $B^I(f)$};
\draw [rounded corners] (0.3,3.6) rectangle (12,4.3);
\draw [rounded corners] (0.3,2.6) rectangle (12,3.3);
\draw [thick, dashed, fill=black!20] (3.5, 1) rectangle (5,1.6);
\draw [thick, dashed, fill=black!20] (6, 2.65) rectangle (7.5,3.25);
\draw [thick, dashed, fill=black!20] (7.8, 3.65) rectangle (9,4.25);
\draw [thick, dashed, fill=black!20] (9.6,5)   rectangle (11.3,5.7);
\node at (4.3,1.3) {\large $\cA$};
\node at (6.7,3)   {\large $\cB$};
\node at (8.2,3.95)   {\large $\cC$};
\node at (10.4,5.3)   {\large $\cD$};
\fill[black!20]  (4.65,3)  ellipse (30pt and 7pt);
\node at (4.65,3) {\large $\cX$};
\draw [thick, color=black] (4.35,1.6) -- (4.65,2.85);
\end{tikzpicture}
\caption{The special case}\label{fig:Spec}
\label{fig:special}
\end{center}
\end{figure}

\begin{lemma}\label{th:special}
Let $f$ be an arbitrary monotone Boolean function and $g$ be an ABM function satisfying $ B^I(f) \subseteq B(g).$ Then there exists an ABM function $h$ such that $B(h) \subset B(f)$ and $\| f, h \| \le \| f, g\|.$
\end{lemma}
\begin{proof}
If $B(g)\subset B(f)$ then we have nothing to prove. Otherwise, we are going to construct the function $h$ with the required properties in multiple steps.

First we partition the boundary set $B(g)$ into three parts according to the above/below relation with respect to the function $f$. Namely, we define
$$
\begin{array}{rl}
	\cA &= ~ B(g)\cap \left(F(f)\setminus \ma(f)\right); \\
	\cB &= ~ B(g)\cap \ma^C(f);\\
    \cC &= ~ B(g)\cap \mi^C(f);\\
	\cD &= ~ B(g)\cap \left(T(f)\setminus \mi(f)\right).
\end{array}
$$
By definition the antichain $B(g) =\cA \cup \cB \cup \cC \cup \cD \cup B^I(f).$
(See  Figure \ref{fig:Spec}.)

\medskip\noindent
By assumption $\cA \cup \cD \neq \emptyset$, so assume \textit{w.l.o.g.} that $\cA\neq \emptyset$ (the other case is symmetric.) Define the set
$$\cX ~ = ~ \ma^C(f) \cap \cA^+.$$
We claim that $\cX \neq \emptyset$. Every  $X \in \cA$ is a non-maximal false point of $f$, thus $X < Y$ for some $Y \in \ma(f)$.
As $g$ is ABM and  $ B^I(f) \subseteq B(g)$, it holds that  $Y \not\in B^I(f)$, hence $Y \in \ma^C(f)$. It follows similarly that
\begin{equation}\label{e-XBgempty}
\cX\subseteq \ma^C(f)\setminus B(g) \ \text{ and }\ \cX\subset (\mi^C(f))^-\ \text{ and }\    \cA=B(g)\cap  \cX^-.
\end{equation}
Since $\cX$ is above the boundary $B(g)$, we have $\cX\subseteq T(g)$, implying the existence of minimal true points of $g$ under $\cX$. Thus, the above equality also implies that
\begin{equation}\label{e-Amingnotempty}
	\cA\cap \mi^C(g)~\neq~\emptyset,
\end{equation}
therefore we have a partition $\cA= \cA^F \cup\cA^T$ where $g(\cA^F)=0,$ $g(\cA^T)=1,$ finally $\cA^T \ne \emptyset. $

Let us now define a monotone Boolean function $h_0$ by moving part of the boundary of $g$ into the boundary of $f$:
$$
\ma(h_0)=\cX \cup (\ma (g)\cap B(f)^+).
$$
By definition, the false points in $B^I(f)$ are also contained in the RHS. It is also clear, that
$$
h_0|_{B(g)\setminus \cA} = g|_{B(g)\setminus \cA}.
$$
It follows then that we have $B(h_0)\subseteq B(f)\cup \cD$ and $T^C(h_0)\subseteq T^C(g)\cup \mi^C(f)$. Furthermore, since $\cX$ is not empty, therefore
$$
\|h_0,f\| ~\leq~ \|g,f\| - |\cX| - |\cA^T| < \|g,f\|.
$$

\medskip\noindent
Now, $h_0$ is not necessarily an ABM function since it can happen that some elements of $\cX \cap \ma (h_0)$ may be  covered by elements of $T^C(h_0)\subseteq T^C(f)$. We can apply (only) push down operations from Lemma~\ref{lm:enzo} for such covering pairs to remove the comparable maximal false and minimal true points from $\cX$ and $T^C(h_0)$ without leaving $B(f).$ Note, that we make at most one change in the value of $h_0$ for every element of $\cX$.

Denote the derived monotone Boolean function by $h_1.$ It is easy to see that $h_1$ is an ABM function, and $B(h_1)\subseteq B(f) \cup \cC.$ Furthermore we have
\begin{equation}\label{eq:dist1}
\|f, h_1 \| \le \|f, g \| - |\cA^T|.
\end{equation}

\bigskip\noindent
In the second phase of the proof we perform the analogous process to eliminate $\cC$. Substituting the ABM function $g$ with $h_1$, we repeat the partitioning process with $B(h_1)$ instead of $B(g).$ Here partition class $\cA$ will be automatically empty. If partition class $\cC$ is also empty then we are done. Otherwise we can repeat the process with the dual notions. This will provide first a monotone Boolean function $h_2$ with boundary $B(h_2) \subseteq B(f)$ with $\|f, h_2 \| \le \|f, h_1 \|$ but which is not automatically an ABM function. Then repeating the lift up / push down operations we get the ABM function $h_3$ with $h_2$ with $B(h_3) \subseteq B(f)$ and $\|f, h_3 \| \le \|f, h_2 \|.$ This finishes the proof of Theorem \ref{th:maybe}.
\end{proof}

\subsection{The general case: $B^I(f)\not\subset B(g).$}\label{sec:general}
The second part of our proof reduces the general case to the case in Lemma \ref{th:special}.)

\begin{proof}[Finishing the proof of Theorem \ref{th:maybe}]

If $B(g) \subset exB(f)$ then we have nothing to prove. So assume the opposite.
First we partition the set $B(g)$ into three parts similarly as in proof of Lemma \ref{th:special}
$$
\begin{array}{rl}
	\cA &= ~ B(g)\cap \left(F(f)\setminus \ma(f)\right),\\
	\cB &= ~ B(g)\cap B(f),\\
	\cC &= ~ B(g)\cap \left(T(f)\setminus \mi(f)\right).
\end{array}
$$
Consequently we have $B(g) \subseteq \cA \cup B(f) \cup \cC.$ Define the sets
$$
\cX ~ = ~ \Delta^-(f) \cap \cA^+ \quad\text{and}\quad \cY~ = ~ \Delta^+(f) \cap \cC^-.
$$
We also define the following two subsets of $B^I(f)$:
$$
\cX' ~ = ~ \abv(\Delta^-(f)) \cap B^I(f) \quad\text{and}\quad \cY'~ = ~ \blw(\Delta^+(f)) \cap B^I(f).
$$
Now we define a new monotone Boolean function $f'$ as follows
$$
f'(Z)=\left\{
   \begin{array}{ll}
             g(Z), & \hbox{if } Z\in \cX' \cup \cY' \\
             f(Z), & \hbox{otherwise.}
   \end{array}
   \right.
$$

\begin{lemma}\label{th:new}
\begin{align}
\ma^C(f') &= \ma^C(f) \cup \cX \cup \cY' \label{eq:new1}\\
B^I(f') &= B^I(f)\setminus (\cX' \cup \cY') \label{eq:new2} \\
\mi^C(f') &= \mi^C(f) \cup \cY \cup \cX' \label{eq:new3}.
\end{align}
\end{lemma}
\noindent Indeed, $g(Z_1)=1 : Z_1\in \cX'$ and $g(Z_2)=0 : Z_2\in \cY'$ since they are $\abv(g)$ and $\blw(g)$ respectively. Furthermore $Z_3\in \Delta^-(f)$ was $\not\in \ma^C(f)$ because there were some elements from $\mi^I(f)$ above it. But all these elements became false in $f'$, therefore $Z_3 \in \ma^C(f')$ holds indeed. A similar reasoning shows that $Z_4 \in \cY'$ becomes a maximal false point of $f'$ This proves (\ref{eq:new1}). The proof of (\ref{eq:new3}) is analogous, which in turn proves (\ref{eq:new2}) as well.

\medskip\noindent Now we are in the position to apply Theorem \ref{th:maybe} for the monotone Boolean function $f'$ and the ABM function $g.$ Indeed, by Lemma \ref{th:new} the two Boolean functions satisfy the conditions on the $B^I(f')$. Therefore there is an ABM function $h$ with the properties, that $B(h)\subseteq B(f')$ furthermore $\| h,f'\| \le \|g,f'\|.$

The remaining part of the proof of Theorem~\ref{th:maybe} is to show that
\begin{align}
& B(h) \subseteq exB(f)\label{eq:new4} \\
& \| h,f\| \le \|g,f\|. \label{eq:new5}
\end{align}
The relation (\ref{eq:new4}) is only a reformulation of Lemma~\ref{th:new}. Inequality (\ref{eq:new5}) can be proved as follows: from the fact that whenever $f(Z) \ne f'(Z)$ then $g(Z)=f'(Z)$ therefore $ \| g,f\| = \|g,f'\|+ |\cX'| + |\cY'|.$ When our algorithm in the proof of Theorem~\ref{th:maybe} determines the ABM function $h$ then several lift up / push down operations happen within $B(f').$ These operations change the distances between $f'$ and $g$ in the same way as between $f$ and $g,$ except if there is a push down operation in $\cX'$ or a lift up operation in $\cY'$. Therefore $ \| h,f\| \leq \|h,f'\|+ |\cX'| + |\cY'| \le \|g,f\|.$
\end{proof}

\section{Some computational complexity questions about ABM functions} \label{closest}
\medskip\noindent
In this section we discuss some computational aspects of the problems considered in the paper. The computational complexity of problems for Boolean functions depends on the representation of the function\footnote{Note that representation is important, for example, for graphs as well, but there the difference between, say, the adjacency matrix and adjacency list representations is only polynomial.
For Boolean functions, on the other hand, the difference in size between different representations can be exponential.}.

For monotone Boolean functions, monotone DNF and CNF are natural representations. Such a representation is irredundant if deleting a term or a clause results in a different function. Given a monotone DNF or CNF, an irredundant representation can be obtained in polynomial time by deleting terms and clauses. An irredundant DNF of a monotone Boolean function $f$ is equivalent  to a listing of $\mi(f)$, and similarly for CNF and $\ma(f)$. We will consider representations by listing either $\mi(f)$ or $B(f)$.

For a given class of Boolean functions the \textit{recognition} problem is to decide if a function belongs to that class. The problem of \textit{duality} for a monotone Boolean function $f$ represented by the set $\mi(f)$ is to decide the equality $X=\ma(f)$ for a given subset $X\subseteq \{0,1\}^n$. Note that recognizing $X\subseteq \ma(f)$ can be decided in $poly(n,m,|X|)$ time, where $m=|\mi(f)|$. The true complexity of duality is not known, yet. Fredman and Khachiyan \cite{FK1996} provided two algorithms that solve the duality problem in subexponential time. The so called Berge multiplication was also shown to be implementable to run in subexponential time by Boros, Elbassioni, and Makino \cite{BEM2008}. All three approaches depend on some branching choices. Recently Elbassioni \cite{E2026} proved a superpolynomial lower bound for all three algorithms, no matter what branching choices are implemented.

We observe first that the recognition problem for ABM functions is polynomial, while the duality problem is as hard as the general case.

\begin{prop}
Given $\mi(f)$ it can be decided in polynomial time if $f$ is an ABM function.
\end{prop}

\begin{proof}
The function $f$ is \textit{not} ABM iff it has a maximal false point which is comparable to some point in $\mi(f)$. Candidates for such a point are the $O(n \cdot |\mi(f)|)$ lower neighbors of $\mi(f)$. Each candidate can be tested for being maximal false by checking that all its upper neighbors are above some point in  $\mi(f)$. The number of such comparisons is $O(n^2 \cdot |\mi(f)|^2)$.
\end{proof}

\begin{prop}
There is a polynomial time reduction from the general dualization problem to the ABM dualization problem.
\end{prop}
\begin{proof}
The reduction is simply the addition of a dummy variable, already mentioned in the introduction. Thus, given a monotone Boolean function $f$ in $n$ variables, let us define its \textit{dummy extension} in $(n+1)$ variables by $g(x_1,\dots,x_n,x_{n+1})=f(x_1,\dots,x_{n})$. Note that we have
\[
    \mi(g)=\{(\bx,0)\mid \bx\in \mi(f)\} \text{ and } \ma(g)=\{(\bx,1)\mid \bx\in \ma(f)\}.
\]
Consequently, $g$ is always an ABM function and the duality problem for $g$ is polynomially equivalent with the duality problem for $f$.
\end{proof}
Now we turn to the problem of finding an ABM approximation of a monotone Boolean function $f$. Here we assume that $f$ is given by a listing of its boundary $B(f)$.  Lemma~\ref{lm:enzo}  implies the following.

\begin{prop}
Given $B(f)$, an ABM function $g$ such that $B(g) \subseteq B(f)$ can be found in polynomial time.
\end{prop}

Determining the complexity of finding an ABM function closest to a given monotone function, or finding an ABM function within the extended boundary having
boundary of minimal size seem to be interesting open problems.

\bibliographystyle{plain}

\end{document}